\documentclass[11pt,a4paper]{article}
\usepackage[margin=21mm]{geometry}
\usepackage{amsmath,amssymb,amsthm}
\usepackage[hidelinks]{hyperref}
\newtheorem{theorem}{Theorem}
\newtheorem{lemma}[theorem]{Lemma}
\newtheorem{proposition}[theorem]{Proposition}
\newcommand{\N}{\mathbb N}
\newcommand{\Z}{\mathbb Z}
\newcommand{\Hs}{H_s^W}
\newcommand{\norm}[1]{\lVert #1\rVert}
\newcommand{\doi}[1]{\href{https://doi.org/#1}{\nolinkurl{#1}}}
\title{Parity refinement of dyadic grids\\ and sharp sampling in weighted Walsh spaces}
\author{Sergo A. Episkoposian\\
\small National Polytechnic University of Armenia, Yerevan, Armenia\\
\small \href{mailto:sergo.episkoposyan@polytechnic.am}{sergo.episkoposyan@polytechnic.am}}
\date{}
\begin{document}
\maketitle

\begin{abstract}
We study \(L_2\) recovery from point values in weighted Walsh spaces. For polynomial weights \((1+k)^{2s}\), with \(s\) the order of dyadic smoothness, the parity refinement \(P_N^\#\) of the \(N=2^m\) grid satisfies
\[
 (N+1)^{-s}\le g_N(I_s)\le e(P_N^\#;I_s)\le N^{-s},
 \qquad s\ge1.
\]
Thus the sharp asymptotic sampling constant is one along dyadic cardinalities. For every positive nondecreasing spectral weight sequence with summable reciprocals, parity and its complement minimize the error over all choices of the appended binary digit. Strictly increasing weights give uniqueness. For polynomial weights and \(s\ge1\), these are also the only optimal half-size subsets of the \(2N\)-point grid. For \(1/2<s<1\), we determine the exact limiting error of these fixed designs, with a constant greater than one. The same constant describes equispaced periodic sampling with the corresponding trigonometric weights.
\end{abstract}


\section{Introduction}

Let \(G=\{0,1\}^{\N}\) with coordinatewise addition modulo two and normalized Haar measure. Write \(w_k\) for the Walsh--Paley characters on \(G\), indexed by \(k\ge0\). We consider the identity \(I_s:\Hs\to L_2(G)\), where
\begin{equation}\label{eq:norm}
 \norm{f}_{\Hs}^2=\sum_{k\ge0}(1+k)^{2s}|c_k|^2,
 \qquad f=\sum_{k\ge0}c_k w_k,\quad c_k\in\mathbb C .
\end{equation}
The Walsh characters and their group interpretation are classical \cite{Fine,GES}. The choice of exact weight in \eqref{eq:norm} comes from the positive \(L_2\) realization of the dyadic derivative \(D w_k=k w_k\), \(\operatorname{Dom}D=\{f:\sum k^2|c_k|^2<\infty\}\) \cite{BW}. This is the dyadic Bessel-potential realization, with norm \(\norm{(I+D)^s f}_2\). Thus the unit ball consists of solutions of \((I+D)^s f=h\) with \(\norm h_2\le1\). The shift retains the constant mode and makes the inverse bounded. Weights constant on dyadic blocks yield equivalent norms when their block values are comparable to \(2^{2sj}\) on \(2^j\le k<2^{j+1}\). Such weights arise naturally in Walsh spaces considered for digital quadrature \cite{DP}. The exact normalization matters here because constant block weights produce plateaus in the singular values.

Use the convention \(a_n(T)=\inf_{\operatorname{rank} A<n}\norm{T-A}\) for approximation numbers, with the infimum over bounded linear \(A\). The diagonal form of \(I_s\) gives \(a_n(I_s)=n^{-s}\). For \(s>1/2\), point values are continuous functionals on \(\Hs\), by Cauchy--Schwarz and \(\sum_{k\ge0}(1+k)^{-2s}<\infty\). Write \(e(P;I_s)\) for the smallest worst-case error in \(L_2(G)\) on the unit ball using values at a finite set \(P\), and \(g_N(I_s)=\inf_{|P|=N}e(P;I_s)\). General sampling theory gives \(g_N(I_s)\asymp_s N^{-s}\) \cite{DKU}. A leading-constant result asks how closely a particular set of \(N\) points can match the error \(a_{N+1}(I_s)\) from arbitrary linear information.

For \(N=2^m\), the first \(N\) Walsh coefficients recover the dyadic cell averages. With one additional binary digit of spatial resolution, a sampler chooses one half of each cell. This compares standard and linear information \cite{NW,KU}. Digital-net duality and discrete Walsh transforms provide the sampling framework \cite{LDH}. Theorem~\ref{opt} identifies parity as optimal for every nondecreasing weight sequence with summable reciprocals, and uniquely optimal up to complementation for strictly increasing weights. An intersection of coordinate subspaces gives the comparison. Polynomial weights then calibrate the error against \(a_{N+1}\). Reflected alias classes yield the finite bound for \(s\ge1\), while a modulus argument identifies the minimizing fractional class and its exact limiting error.

The classical Poincar\'e and convexity arguments underlying the case \(s\ge1\) are used here as benchmarks. For fractional periodic functions vanishing at a point, Bianchi and Brasco \cite[Appendix A, Proposition A.2]{BB} obtain a coercive inequality for the Gagliardo seminorm with the intrinsic distance on the circle, with estimates at the endpoints of the fractional range. We determine the exact spectral constant governing these sampling designs. Its root equation is the secular equation for a diagonal quadratic form subject to a point constraint. We are not aware of prior results characterizing parity refinements as the minimizers for nondecreasing weights or identifying their exact fractional sampling constant.

The parameter \(s\) measures smoothness on the dyadic group. Absolute uniform convergence in \eqref{eq:norm} gives continuity on \(G\) for \(s>1/2\). Under the usual binary identification with \([0,1)\), an interior dyadic rational has two binary representatives, so the group-continuous representative can have a jump in the interval topology. For \(s\ge1\), a Euclidean-continuous representative must be constant, whereas ordinary Sobolev spaces contain smooth nonconstant functions. We prove the assertion in Section~\ref{sec:context}.

\section{The recovery radius and the digital design}

Write \(N=2^m\), with \(m\ge0\), and, for a vector \(\varepsilon\in\{0,1\}^m\), let \(\eta(\varepsilon)=\sum_{i=1}^m\varepsilon_i\bmod 2\). The usual grid consists of \((\varepsilon,0,0,\ldots)\). We use
\begin{equation}\label{eq:grid}
 P_N^\#=\{(\varepsilon,\eta(\varepsilon),0,0,\ldots):
                    \varepsilon\in\{0,1\}^m\}.
\end{equation}
These are terminating binary expansions if the nodes are represented in \([0,1)\).

\begin{theorem}\label{thm:main}
For every \(s\ge1\) and every \(N=2^m\),
\begin{equation}\label{eq:sandwich}
 (N+1)^{-s}\le g_N(I_s)\le e(P_N^\#;I_s)\le N^{-s}.
\end{equation}
In particular, both \(N^s g_N(I_s)\) and \(N^s e(P_N^\#;I_s)\) converge to one along powers of two.

If \(1/2<s<1\), then as \(N=2^m\to\infty\),
\begin{equation}\label{eq:small}
 N^s e(P_N^\#;I_s)=\lambda_s^{-1/2}+O_s(N^{-1}),
\quad
 2\lambda_s\sum_{j=1}^{\infty}\frac{1}{(2j)^{2s}-\lambda_s}=1,
 \qquad 0<\lambda_s<1 .
\end{equation}
\end{theorem}

The Hilbert-space radius formula follows from orthogonal projection. If \(L_P f=(f(x))_{x\in P}\), the projection of \(f\) onto \((\ker L_P)^\perp\) is determined by the data and is the minimum-\(\Hs\)-norm interpolant. Applying \(I_s\) to this projection gives worst-case error at most \(\norm{I_s|_{\ker L_P}}\). Inputs \(f\) and \(-f\) in the kernel give the reverse bound for any reconstruction, including nonlinear ones. The attaining projection has rank at most \(|P|\). Hence
\begin{equation}\label{eq:radius}
 e(P;I_s)=\norm{I_s|_{\ker L_P}},\qquad g_N(I_s)\ge a_{N+1}(I_s).
\end{equation}
This is the standard Hilbert-space radius formula \cite{MR,NW}.

Write \(k=qN+r\), \(0\le r<N\). The binary supports of \(qN\) and \(r\) are disjoint, so \(qN+r=(qN)\oplus r\) and \(w_{qN+r}=w_{qN}w_r\). In the formula
\(w_k(x)=(-1)^{\sum_{\nu\ge0}k_\nu x_{\nu+1}}\), \(k_\nu\) denotes the \(\nu\)th binary digit of \(k\). When \(x\in P_N^\#\), its coordinates above the parity digit vanish. For even \(q\), \(w_{qN+r}|_{P_N^\#}=w_r|_{P_N^\#}\). For odd \(q\), the parity digit multiplies \(w_r|_{P_N^\#}\) by \(w_{N-1}|_{P_N^\#}\) and thus complements the low \(m\) bits of \(r\). Consequently, for each \(0\le t<N\), the frequencies with restriction \(w_t|_{P_N^\#}\) are
\begin{equation}\label{eq:indices}
 k_{q,t}=\begin{cases}
 qN+t,&q\text{ even},\\
 qN+N-1-t,&q\text{ odd}.
 \end{cases}
\end{equation}
The restrictions of \(w_0,\ldots,w_{N-1}\) form an orthonormal basis for the uniform measure on the grid. The discrete Walsh transform of the data therefore gives the block sums \(\sum_{q\ge0} c_{k_{q,t}}\). Absolute convergence justifies evaluating and rearranging these sums.

It is useful to reindex the block by \(j\in\Z\), assigning \(q=0\) to \(j=0\), \(q=2j\) to \(j>0\), and \(q=2|j|-1\) to \(j<0\). If \(\alpha=(t+1)/N\), the normalized spectral locations \((1+k_{q,t})/N\) are
\begin{equation}\label{eq:loc}
 x_{j,N}(\alpha)=|2j+\alpha|+N^{-1}\mathbf 1_{\{j<0\}} .
\end{equation}
Thus, with \(p=2s\), \(N^s e(P_N^\#;I_s)\) is the maximum over \(t\) of \(\mu_{N,s}(\alpha)^{-1/2}\), where
\begin{equation}\label{eq:finitevar}
 \mu_{N,s}(\alpha)=\inf_{\substack{c\ne0,\ \sum_{j\in\Z}c_j=0\\
                     \sum_j(1+|j|)^p|c_j|^2<\infty}}
 \frac{\sum_{j\in\Z}x_{j,N}(\alpha)^p |c_j|^2}{\sum_{j\in\Z}|c_j|^2}.
\end{equation}
Indeed, both squared norms in the kernel are sums over disjoint blocks, giving the upper bound by the worst block. Restricting the coefficient sequence to a single block gives equality.

The reconstruction corresponding to \eqref{eq:radius} can also be written directly from the transformed samples. If \(y_t\) is the block sum for \(t\), the coefficient of \(w_{k_{q,t}}\) in the minimum-norm interpolant is
\[
  y_t\,\frac{(1+k_{q,t})^{-2s}}{\sum_{\ell\ge0}(1+k_{\ell,t})^{-2s}}.
\]
This follows from weighted Cauchy--Schwarz with equality in each block. For comparison, on the grid with no parity digit \(w_0-w_N\) vanishes at every node. Its norm ratio gives
\[
 \liminf_{m\to\infty}N^s e(P_N^{\,0};I_s)\ge\sqrt{2},
\]
where \(P_N^{\,0}\) denotes that grid. For \(s\ge1\), this separates the ordinary grid from the parity design at the level of the leading constant.

\section{Which extra digit is optimal?}

For any Boolean function \(b\) on \(\{0,1\}^m\), let \(P(b)\) be the set in \eqref{eq:grid} with \(b\) in place of \(\eta\). Write \(P_{2N}^{0}\) for the grid of all terminating strings of length \(m+1\).

\begin{theorem}\label{opt}
Let \(0<\rho_0\le\rho_1\le\cdots\) and \(\sum_{k\ge0}\rho_k^{-1}<\infty\). Define \(H_\rho\) by \(\norm f_{H_\rho}^2=\sum_k\rho_k|c_k|^2\) and write \(I_\rho:H_\rho\to L_2(G)\) for the embedding. For every \(N=2^m\) and every Boolean rule \(b\),
\[
 e(P(b);I_\rho)\ge e(P_N^\#;I_\rho)=e(P(1-\eta);I_\rho).
\]
If the weights increase strictly, equality holds only for \(b=\eta\) or \(b=1-\eta\).

For \(\rho_k=(1+k)^{2s}\), \(s\ge1\), these are also the only minimizers over all \(N\)-element subsets of \(P_{2N}^{0}\).
\end{theorem}

\begin{proof}
Let \(H\) be the normalized Walsh matrix on the first \(m\) digits, with rows indexed by \(\varepsilon\) and columns by \(r=0,\dots,N-1\). Set
\[
 U=H^*\operatorname{diag}((-1)^{b(\varepsilon)})H .
\]
For \(z_q=(c_{qN+r})_{0\le r<N}\), vanishing on \(P(b)\) is equivalent to
\[
 \sum_{q\ {\rm even}}z_q+U\sum_{q\ {\rm odd}}z_q=0.
\]
The series converge absolutely by Cauchy--Schwarz and the reciprocal-weight hypothesis. The matrix \(U\) is real and unitary. For parity it reverses coordinates, and for complementary parity it is the negative reversal. Changing signs in odd bands preserves both norms, so the two parity radii coincide.

The kernel formula \eqref{eq:radius} applies since evaluations on \(H_\rho\) are bounded. The alias decomposition \eqref{eq:indices} is independent of the weights, and both squared norms split over the same blocks. Thus, with all infima restricted to finite-energy sequences, put
\[
 R_t=\inf_{\sum_q a_q=0,\ \sum_q|a_q|^2=1}
             \sum_{q\ge0}\rho_{k_{q,t}}|a_q|^2,\qquad
 R=\min_{0\le t<N}R_t=e(P_N^\#;I_\rho)^{-2}.
\]
Choose \(t\) attaining this finite minimum. For any \(\delta>0\), choose such a sequence with energy at most \(R+\delta\).
Put \(F_l=\operatorname{span}\{e_0,\dots,e_l\}\subset\mathbb C^N\). The dimensions of \(F_t\) and \(UF_{N-1-t}\) add to \(N+1\), so choose a unit vector \(x\) in their intersection and set \(y=U^*x\). The vectors \(z_q=a_qx\) for even \(q\) and \(z_q=a_qy\) for odd \(q\) define a unit \(L_2\) element of the sampling kernel. Its squared source norm is at most
\[
 \sum_{q\ {\rm even}}\rho_{qN+t}|a_q|^2+
 \sum_{q\ {\rm odd}}\rho_{qN+N-1-t}|a_q|^2\le R+\delta,
\]
by monotonicity. Hence \(e(P(b);I_\rho)\ge(R+\delta)^{-1/2}\). Let \(\delta\downarrow0\).

Suppose now that the weights increase strictly. The infimum defining \(R\) is attained. Indeed, bounded energy gives uniformly small squared tails because \(\rho_k\to\infty\), and uniformly small absolute tails by summability of the reciprocal weights. A coordinatewise convergent subsequence thus preserves both constraints, and Fatou's lemma gives attainment. For a minimizer, variations in the directions \(e_i-e_j\) and their imaginary multiples imply that \((\rho_{k_{q,t}}-R)a_q\) is independent of \(q\). This constant is nonzero: otherwise at most one coordinate could be nonzero, contradicting the constraints. Consequently every \(a_q\) is nonzero.

Use this minimizer in the preceding construction. If the radii are equal, the test vector must have energy exactly \(R\). Strict increase within each band forces \(x\) and \(y\) to be supported at \(t\) and \(N-1-t\), respectively. Thus \(Ue_{N-1-t}=\pm e_t\), since \(U\) is real. Multiplication by \(H\) gives \((-1)^b=\pm w_t w_{N-1-t}=\pm w_{N-1}\) on the prefixes. This proves uniqueness.

For the polynomial weights, an \(N\)-element subset outside this family of graphs misses a whole level-\(m\) cell. For \(N>1\) its indicator has Walsh coefficients of modulus \(1/N\) at \(k<N\) and zero elsewhere. Its squared source-to-target norm ratio is \(N^{-1}\sum_{k=1}^N k^{2s}<N^{2s}\), excluding optimality by \eqref{eq:sandwich}. For \(N=1\) both sets are graphs.
\end{proof}

Strictness is essential for uniqueness. If \(\rho_k=1\) for \(k<2N\) and \(\rho_k=(k-2N+2)^2\) thereafter, then \(a_{N+1}(I_\rho)=\norm{I_\rho}=1\). Every \(N\)-point set has radius one.

\section{The limiting Fourier problem}

Let \(V_s\) denote the space of coefficient sequences used in \eqref{eq:finitevar}, including the zero sequence. Define, for \(0\le\alpha\le1\),
\begin{equation}\label{eq:limvar}
 \mu_s(\alpha)=\inf_{0\ne c\in V_s}
       \frac{\sum_j |2j+\alpha|^{2s}|c_j|^2}{\sum_j |c_j|^2}.
\end{equation}
The constraint is well defined since \(s>1/2\) and implies uniform coercivity on \([0,1]\), compare the periodic estimate \cite[(A.6)]{BB}. In fact \(|2j+\alpha|\ge |j|\) for \(j\ne0\), and
\[
 |c_0|^2\le \left(\sum_{j\ne0}|j|^{-2s}\right)
                    \sum_{j\ne0}|j|^{2s}|c_j|^2 .
\]
In particular all infima in \eqref{eq:limvar} are positive.

\begin{lemma}\label{lem:fourier}
If \(s\ge1\), then \(\mu_s(\alpha)\ge1\) for \(0\le\alpha\le1\), and \(\mu_s(1)=1\). If \(1/2<s<1\), then \(\mu_s\) has its unique minimum at \(\alpha=0\), with \(\mu_s(0)=\lambda_s\) as in \eqref{eq:small}.
\end{lemma}

\begin{proof}
Given \(c\in V_s\), define \(u(x)=\sum_j c_j e^{i\pi(2j+\alpha)x}\) for \(x\in\mathbb R\). The series is uniformly convergent, \(u(x+1)=e^{i\pi\alpha}u(x)\), \(u(0)=u(1)=0\), and \(\norm{u}_{L_2(0,1)}^2=\sum_j|c_j|^2\). For \(s\ge1\), \(u\in H_0^1(0,1)\). The Dirichlet Poincar\'e inequality gives
\[
 \sum_j (2j+\alpha)^2|c_j|^2
   =\pi^{-2}\norm{u'}_{L_2(0,1)}^2\ge \sum_j|c_j|^2.
\]
Jensen's inequality for \(v\mapsto v^s\), applied with probabilities \(|c_j|^2/\sum_\ell|c_\ell|^2\), yields the claimed lower bound. At \(\alpha=1\) the vector supported on \(j=0,-1\) with entries \(1,-1\) gives equality.

Now let \(1/2<s<1\). For any real \(\xi\),
\[
 \int_{\mathbb R}\frac{|e^{i\pi\xi h}-1|^2}{|h|^{1+2s}}\,dh
   =C_s|\xi|^{2s},\qquad
 C_s=\int_{\mathbb R}\frac{|e^{i\pi h}-1|^2}{|h|^{1+2s}}\,dh\in(0,\infty).
\]
Convergence at zero uses \(s<1\), and convergence at infinity uses \(s>0\). Apply Parseval on \((0,1)\) to \(u(\cdot+h)-u\) after removing the factor \(e^{i\pi\alpha x}\), and use Tonelli. The resulting integral is
\begin{equation}\label{eq:diff}
  \int_{\mathbb R}\frac{\norm{u(\cdot+h)-u}_{L_2(0,1)}^2}{|h|^{1+2s}}\,dh
     = C_s\sum_j |2j+\alpha|^{2s}|c_j|^2.
\end{equation}
We use the pointwise principle behind the fractional diamagnetic inequality (compare \cite[Lemma 3.1]{DA} in the magnetic setting). The modulus \(v=|u|\) is continuous and \(1\)-periodic on \(\mathbb R\), and vanishes at zero. Its difference integral is at most \eqref{eq:diff} by the reverse triangle inequality. Applying periodic Parseval and Tonelli to \(v\) shows that its Fourier coefficients \(d_j\) have finite \(\sum_j |2j|^{2s}|d_j|^2\). Cauchy--Schwarz and \(2s>1\) give \(\sum_j|d_j|<\infty\). Their Fourier series represents \(v\) pointwise by continuity and \(L_2\) uniqueness, giving \(\sum_jd_j=0\). The \(L_2\) norms of \(u\) and \(v\) coincide. Hence the quotient for \(c\) is bounded below by that for \(d\) at \(\alpha=0\), proving \(\mu_s(\alpha)\ge\mu_s(0)\).

To see that the inequality is strict for \(\alpha>0\), first note that \eqref{eq:limvar} has a minimizer. An \(\ell_2\)-normalized minimizing sequence is bounded in the weighted space by coercivity. A subsequence converges weakly there and strongly in \(\ell_2\), since the weights tend to infinity. The zero-sum constraint is continuous in the weighted space, and the numerator is weakly lower semicontinuous. Apply \eqref{eq:diff} to a minimizing \(u\). At \(h=1\) the integrand before multiplication by the kernel is \(|e^{i\pi\alpha}-1|^2\norm{u}_2^2>0\) for \(u\) and zero for \(|u|\). Continuity in \(h\) gives a strict decrease on an interval of positive length near \(1\). This proves \(\mu_s(\alpha)>\mu_s(0)\).

It remains to calculate \(\mu_s(0)\). Put \(b_j=(2|j|)^{2s}\) for \(j\ne0\). For \(0<\lambda<2^{2s}\), the inequality \(\sum_j |2j|^{2s}|c_j|^2\ge\lambda\sum_j |c_j|^2\) on \(V_s\) is equivalent to
\[
 \lambda\Big|\sum_{j\ne0}c_j\Big|^2
              \le\sum_{j\ne0}(b_j-\lambda)|c_j|^2 .
\]
Weighted Cauchy--Schwarz gives the optimal constant
\(\sum_{j\ne0}(b_j-\lambda)^{-1}\) for the ratio of the squared sum to the quadratic form on the right. Equality is attained by \(c_j=(b_j-\lambda)^{-1}\) for \(j\ne0\) and \(c_0=-\sum_{j\ne0}c_j\). This vector lies in \(V_s\) since its weighted squared tail is summable. The function \(2\lambda\sum_{j\ge1}((2j)^{2s}-\lambda)^{-1}\) is continuous and strictly increasing on \([0,2^{2s})\), by locally uniform convergence and termwise monotonicity. It starts at zero and diverges at \(2^{2s}\). At \(\lambda=1\) it exceeds \(2\sum_{j\ge1}((2j)^2-1)^{-1}=1\), where the last sum telescopes. The unique root is therefore in \((0,1)\), and the equality vector proves \(\mu_s(0)=\lambda_s\).
\end{proof}

\begin{proof}[Proof of Theorem~\ref{thm:main}]
The pointwise comparison in \eqref{eq:loc} gives \(\mu_{N,s}(\alpha)\ge\mu_s(\alpha)\). For \(s\ge1\) combine Lemma~\ref{lem:fourier} with \eqref{eq:radius} and \eqref{eq:finitevar}. This proves both finite inequalities and the asserted limits.

For \(1/2<s<1\) the same comparison yields \(\min_t\mu_{N,s}((t+1)/N)\ge\lambda_s\). For an upper bound use \(t=0\), so that \(\alpha=1/N\) and \(x_{j,N}(\alpha)\le 2|j|+N^{-1}\) for \(j\ne0\), with \(x_{0,N}=N^{-1}\). Take the equality vector for \(\mu_s(0)\) normalized by \(\sum_j|c_j|^2=1\). Then \(|c_0|^2\le1\), and
\[
 \begin{aligned}
 \mu_{N,s}(1/N)
 &\le (1+(2N)^{-1})^{2s}\lambda_s+N^{-2s}|c_0|^2\\
 &\le (1+(2N)^{-1})^{2s}\lambda_s+N^{-2s}.
 \end{aligned}
\]
Since \(2s>1\) and \(\lambda_s>0\) for fixed \(s\), taking inverse square roots gives \eqref{eq:small}.
\end{proof}

The worst finite blocks satisfy \(t_N/N\to0\) in the fractional range. Indeed, the mean value bound
\(\big||2j+\alpha|^{2s}-|2j+\beta|^{2s}\big|\le K_s|\alpha-\beta|(1+|j|)^{2s}\),
together with uniform coercivity, gives continuity of \(\mu_s\). The finite comparison forces \(\mu_s((t_N+1)/N)\to\lambda_s\). Its unique minimum at zero proves the assertion.

The root \(\lambda_s\) increases strictly with \(s\), since the left side of its defining equation decreases at fixed \(\lambda\). Dominated convergence gives \(\lambda_s\to1\) as \(s\uparrow1\). At the other endpoint,
\(\lambda_s^{-1}=2^{1-2s}\zeta(2s)+O(1)\), hence \(\lambda_s\sim2s-1\).
To justify the bounded remainder, put \(b_j=(2j)^{2s}\ge2j\) and use
\(0\le(b_j-\lambda_s)^{-1}-b_j^{-1}\le2b_j^{-2}\).
Thus the normalized radius grows like \((2s-1)^{-1/2}\).

\section{Equispaced recovery on the circle}\label{sec:periodic}

On \(\mathbb T=\mathbb R/\mathbb Z\), let \(J_s\) be the embedding into \(L_2(\mathbb T)\) of the space with squared norm
\(\sum_{k\in\Z}(1+|k|)^{2s}|\widehat f(k)|^2\).
The approximation numbers are
\(a_n(J_s)=(1+\lfloor n/2\rfloor)^{-s}\) for \(n\ge1\).
Classical widths and recovery are treated in \cite{Pinkus,MR}. For \(H^1([0,1])\to L_2([0,1])\), \cite[Remark 6.4]{NSU} notes asymptotic agreement with singular numbers. Periodic widths, recovery on the line, and periodic lower bounds are discussed in \cite{FS}, \cite{SL}, and \cite{HKNV}, respectively.

Two exact benchmarks follow from Poincar\'e \cite{HLP}. For \(H^1_0(0,1)\) with norm \(\norm{f'}_2\), the sine basis gives \(a_n=1/(\pi n)\). Equidistant interior nodes and Poincar\'e on each gap give \(g_N=a_{N+1}\). For periodic squared weights \((1+k^2)^s\), \(s\ge1\), at \(N=2M\) one obtains \(g_N=a_{N+1}=(1+M^2)^{-s/2}\). Indeed, Poincar\'e on uniform gaps gives \(\sum k^2|\widehat f(k)|^2\ge M^2\norm f_2^2\) on the sampling kernel. Jensen gives the upper bound, and the singular values give the lower bound. The shifted-weight result below is included for comparison, with no independent priority claim for this proposition.

\begin{proposition}\label{prop:periodic}
Let \(U_N=\{0,1/N,\ldots,(N-1)/N\}\). For \(s\ge1\) and every integer \(N\ge1\),
\[
 a_{N+1}(J_s)\le g_N(J_s)\le e(U_N;J_s)\le (N/2)^{-s}.
\]
Thus \(g_N(J_s)/a_{N+1}(J_s)\to1\) along all integers. For \(1/2<s<1\),
\[
 (N/2)^s e(U_N;J_s)=\lambda_s^{-1/2}+O_s(N^{-1}).
\]
\end{proposition}

\begin{proof}
For \(s\ge1\), every function in the sampling kernel is in \(H^1(\mathbb T)\). The Dirichlet Poincar\'e inequality on each interval of length \(1/N\) gives \(\norm{f'}_2\ge\pi N\norm f_2\). The inequality \((1+|k|)^{2s}\ge |k|^{2s}\), Parseval and Jensen give
\[
 \sum_k(1+|k|)^{2s}|\widehat f(k)|^2
 \ge \norm f_2^2
 \left(\frac{\sum_k k^2|\widehat f(k)|^2}{\norm f_2^2}\right)^s
 \ge (N/2)^{2s}\norm f_2^2
\]
for \(f\ne0\). Apply the kernel formula and the universal lower bound.

Let \(1/2<s<1\). The discrete Fourier transform groups the frequencies into \(r+N\mathbb Z\), with \(|r|\le N/2\) and only one representative of the tied class when \(N\) is even. On the scale \(N/2\), their locations are \(|2j+2r/N|+2/N\). Reflection for negative \(r\) reduces the limiting comparison to \(0\le\alpha\le1\) in \eqref{eq:limvar}. Lemma~\ref{lem:fourier} gives the upper bound \(\lambda_s^{-1/2}\) for the normalized radius. Conversely, the block \(r=0\) tested on the equality vector in that lemma has quotient at most \((1+N^{-1})^{2s}\lambda_s+(2/N)^{2s}\). Taking inverse square roots proves the estimate.
\end{proof}

The periodic grid works for every integer \(N\). The Walsh construction uses the full set of \(m\)-bit prefixes and thus requires \(N=2^m\). The limiting quotients are those of reflected Fourier frequencies, whereas the Walsh sample map ordinarily groups frequencies by the low binary digits. The appended parity digit changes the latter grouping into \eqref{eq:indices}. The sign of the correction in \eqref{eq:loc} then preserves the finite upper bound. The common fractional constant describes these two designs. Theorem~\ref{opt} makes the fractional loss unavoidable among all rules for the appended digit. Optimization over unrestricted sample sets lies beyond this comparison.

\section{Regularity and several variables}\label{sec:context}

We justify the claim concerning Euclidean continuity. Let \(E_j\) be conditional expectation onto the dyadic intervals of length \(2^{-j}\) and let \(\Delta_j=E_{j+1}-E_j\). As \(\Delta_j f\) is supported in Walsh frequencies \(2^j\le k<2^{j+1}\), the quantity
\[
 B_m=\left(\sum_{j\ge m}2^{2sj}\norm{\Delta_j f}_2^2\right)^{1/2}
\]
tends to zero for \(f\in\Hs\). Suppose that \(f\) has a Euclidean-continuous representative on \([0,1)\). For each level-\(m\) interval whose right endpoint is less than \(1\), approach its two endpoints by nested dyadic intervals from within it. The differences between endpoint values and the interval mean are sums of the increments \(\Delta_j f\) on those nested intervals because the means converge to the corresponding endpoint values. At a given level \(j+1\), for each choice of endpoint the selected subintervals are disjoint across the level-\(m\) intervals. By Cauchy--Schwarz, the sum of the absolute values of the corresponding increments is bounded by \(2^{m/2}2^{(j+1)/2}\norm{\Delta_j f}_2\). Summing for both endpoints and applying Cauchy--Schwarz in \(j\) bounds the sum of the absolute differences across the level-\(m\) intervals by \(K_s 2^{m(1-s)}B_m\). This tends to zero for \(s\ge1\). Any two dyadic points below \(1\) belong to all sufficiently fine grids and their value difference is bounded by the same sum. Continuity and density give the conclusion.

The tensor-product model represents independent coordinatewise dyadic smoothness. For fixed \(d\ge2\), the tensor product of \(\Hs\) has weights \(\prod_{i=1}^d(1+k_i)^{2s}\). The classical hyperbolic-cross count \cite{DTU} gives approximation numbers of order \(M^{-s}(\log M)^{s(d-1)}\). Dolbeault--Krieg--Ullrich \cite[Theorem 1]{DKU} use \(d_k=a_{k+1}\) in our rank convention. Their bound becomes
\[
 g_{cn}(I_{s,d})^2\le\frac1n\sum_{k\ge n}a_{k+1}(I_{s,d})^2
\]
for a universal integer \(c\). Its hypotheses hold since this tensor-product RKHS is separable and has finite kernel trace. Summing the regularly varying tail and using monotonicity \cite[Corollary 2, Example 28]{DKU} gives explicitly
\[
 g_M(I_{s,d})\asymp_{s,d} M^{-s}(\log M)^{s(d-1)},\qquad s>1/2,\quad M\to\infty.
\] Any Cartesian set of size \(M\) has a coordinate with at most \(M^{1/d}\) nodes. Restriction to that coordinate gives error at least \((1+M^{1/d})^{-s}\), a polynomial gap from the mixed-smoothness sampling order.

For isotropic weights \((1+\max_i k_i)^{2s}\), counting cubes gives \(a_M\asymp M^{-s/d}\). If \(s>d/2\), the parity product grid with \(M=N^d\) attains this order. Indeed, in each product block indexed by \(\boldsymbol t\), the coefficients \(c_{\boldsymbol q}\) of a kernel element sum to zero by the product Walsh transform. Hence
\[
 |c_{\boldsymbol0}|^2\le
 \Big(\sum_{\boldsymbol q\ne0}\norm{\boldsymbol q}_\infty^{-2s}\Big)
 \sum_{\boldsymbol q\ne0}\norm{\boldsymbol q}_\infty^{2s}|c_{\boldsymbol q}|^2 .
\]
The first sum over nonnegative multi-indices converges. For \(\boldsymbol q\ne\boldsymbol0\), \(\max_i(1+k_{q_i,t_i})\ge N\norm{\boldsymbol q}_\infty\), since \(k_{q,t}\ge qN\). Combining this tail bound with the preceding estimate for \(c_{\boldsymbol0}\) and summing over blocks gives squared radius \(O_{s,d}(N^{-2s})\), hence radius \(O_{s,d}(M^{-s/d})\).

In one dimension at \(s\ge1\), the dyadic limit and monotonicity between successive powers of two give
\[
 1=\liminf_{N\to\infty}N^s g_N(I_s)
 \le\limsup_{N\to\infty}N^s g_N(I_s)\le 2^s .
\]
It remains to determine whether Walsh sample sets can attain the leading constant one along all cardinalities. In the mixed-smoothness setting the analogous question concerns the sharp constant and an explicit design, since the order follows from the general estimate.

\paragraph{Acknowledgements.}
The author thanks the editor and the anonymous referees for their suggestions on the function space, the periodic comparison, and the scope of the article.

\paragraph{Funding and competing interests.}
This research received no specific grant. The author declares no competing interests.

\paragraph{Data availability.}
No datasets were used in this theoretical study.

\section*{Declaration of generative AI and AI-assisted technologies in the manuscript preparation process}
During the preparation of this work, the author used ChatGPT (OpenAI) to assist with literature searches,  language editing, and drafting. After using this tool, the author reviewed and edited the content as needed and takes full responsibility for the content of the publication.

\end{document}